\documentclass[11pt]{amsart}
\usepackage[T1]{fontenc}
\usepackage{lmodern,amsmath,mathrsfs,amssymb,amsthm,mathtools}
\usepackage[a4paper,margin=29mm,top=26mm,bottom=28mm]{geometry}
\usepackage{xcolor}
\usepackage[colorlinks=true,linkcolor=blue!40!black,citecolor=blue!40!black,urlcolor=blue!45!black]{hyperref}
\hypersetup{pdftitle={The lower envelope of the graph Grothendieck constant},pdfauthor={}}
\newtheorem{theorem}{Theorem}[section]
\newtheorem{proposition}[theorem]{Proposition}
\newtheorem{lemma}[theorem]{Lemma}
\newtheorem{corollary}[theorem]{Corollary}
\theoremstyle{remark}
\newtheorem*{remark}{Remark}
\numberwithin{equation}{section}
\newtheorem*{ac}{Acknowledgements}

\title[The lower envelope of the graph Grothendieck constant]{The lower envelope of the graph Grothendieck constant}

\author{Jinsong Wu}
\address{Jinsong Wu, Beijing Institute of Mathematical Sciences and Applications, Beijing 101408, China}
\email{wjs@bimsa.cn}

\author{Fulin Yang}
\address{Fulin Yang, Beijing Institute of Mathematical Sciences and Applications, Beijing 101408, China}
\address{Yau Mathematical Sciences Center, Tsinghua University, Beijing 100084, China}
\email{fulinyang@bimsa.cn}
\date{}

\begin{document}
\begin{abstract}
We determine the least asymptotic value of the graph Grothendieck constant as the Lov\'asz number of the complement tends to infinity. 
It equals the classical real Grothendieck constant, answering a question of Alon, Makarychev, Makarychev and Naor. 
The lower bound follows from convergence on bipartite graphs of growing average degree. 
Matching examples are vertex-transitive, with chromatic number equal to the Lov\'asz number of the complement and arbitrarily large odd girth.
\end{abstract}
\maketitle

\section{Introduction}

Grothendieck's 1953 theorem began as a statement about tensor products
\cite{Groth}. The formulation developed by Lindenstrauss and
Pe{\l}czy\'nski in 1968 gives it a simple interpretation on a bipartite
graph \cite{LP,Pisier}. Give each edge a real weight and multiply it by the
product of two signs, one chosen at each end. One way to increase the total score is
to replace each sign by a unit vector and use inner products in place of
sign products. Grothendieck's theorem says that the best vector score is
at most a fixed multiple of the best sign score. The optimal factor over
all bipartite graphs and all edge weights is the classical real
Grothendieck constant, denoted by $K_{\mathrm{G}}^{\mathbb{R}}$
(see below \eqref{eq:real-grothendieck-constant} for the definition). What becomes of this bound on a
graph containing odd cycles, where the vertices cannot be divided into
two such families?

Two developments gave this question its present form. In 1979 Lov\'asz
introduced the theta function to bound the zero-error capacity of a
channel \cite{Lovasz}. 
Applied to the complement of a graph, the theta function gives a
number between the size of the largest clique and the chromatic number.
The separation can be large. For instance,
on a typical random graph with edge density one half, the largest clique
has logarithmic size, while the theta number of the complement has order
the square root of the number of vertices \cite{BE,Juhasz}.

A second development came from quadratic optimization. Nemirovski, Roos
and Terlaky in 1999, and Megretski in 2001, obtained logarithmic upper
bounds by replacing scalar variables with vectors \cite{NRT,Meg}. Could
a constant suffice for signed quadratic forms? In 2003 Kashin and Szarek
showed that the gap can grow at least as fast as the square root of the
logarithm of the number of variables \cite{KS}. In 2004 Charikar and
Wirth gave a logarithmic approximation algorithm for this problem and
applied it to correlation clustering \cite{CW}. These results
raised the question of which properties of the graph supporting the
coefficients determine the gap.

Alon, Makarychev, Makarychev and Naor introduced the graph constant
$\kappa(G)$ (see below \eqref{eq:graph-grothendieck-constant} for the definition)~\cite{AMMN05,AMMN}.
They maximized the ratio of the vector score to the
sign score over all nonzero edge weightings on a fixed graph. The two maxima are one-sided. Reversing every weight can change the ratio. They proved that the constant of a complete graph grows
logarithmically. A clique therefore supplies an immediate lower bound, since one may
support all the weights on its edges. In the other direction they
bounded $\kappa(G)$ by a constant times the logarithm of the Lov\'asz
number of the complement. For perfect graphs the clique size and this
theta number coincide. For a general graph they asked what lower bound
theta alone could guarantee \cite[Section~7]{AMMN}.

Their random-graph example made the gap between the bounds explicit.
On $n$ vertices the clique estimate guarantees only a double logarithm,
while the theta estimate allows a gap of order $\log n$. In 2008 Alon and Berger
settled this test case. They proved that the larger scale is attained
with probability tending to one, and established related lower bounds for
spectrally pseudorandom regular graphs \cite{AB}. In 2010 Alon cited the
perfect, random and pseudorandom cases when he asked whether a fixed
positive multiple of the logarithm of theta is a lower bound for
\emph{every} graph \cite[p.~355]{Alon}. 
In 2011 Laurent and Varvitsiotis
computed the constant for graphs with no $K_{5}$-minor
($K_{5}$ is the complete graph on five vertices) in terms of their
girth \cite{LV}. In their 2012 survey, Khot and Naor asked explicitly whether \emph{any} lower bound could tend to infinity with theta \cite[Section~3]{KN}.

Subsequent work developed two related uses of these parameters. In 2014
Bri\"et, de Oliveira Filho and Vallentin studied how restricting the dimension
of the vectors changes the approximation ratio \cite{BOV}. 
In 2024, Balla, Janzer and Sudakov used the theta number of the complement to bound the
maximum cut of an unweighted graph \cite{BJS}.
For the one-sided ratio considered here, the sublogarithmic examples of
the authors \cite{WY} rule out Alon's logarithmic lower bound.
They still allow the constants to grow at a slower rate. 
We show that the least possible limiting value is already present in the original bipartite inequality.

\begin{theorem}\label{th:envelope}
Among all finite simple graphs $G$ with at least one edge, we have
\begin{align*}
 \lim_{t\to\infty}
 \inf_{\vartheta(\overline{G})\geq t}\kappa(G)=K_{\mathrm{G}}^{\mathbb{R}}
\end{align*}
where $\overline{G}$ is the complement of $G$ and $\vartheta(\overline{G})$ denotes its Lov\'asz theta number.
\end{theorem}

Thus no lower bound that tends to infinity with the theta number can
hold for all graphs. The theorem also identifies the largest constant
that one can guarantee in the limit.

The disproof begins with a bipartite graph of large average degree.
Take any finite matrix witnessing a value close to $K_{\mathrm{G}}^{\mathbb{R}}$ and place its
row and column labels randomly on the two vertex classes. An individual
edge sees two independent labels, so the expected vector score is
exactly the score of the matrix. The expected best sign score approaches the sign optimum of the matrix
as the average degree grows. The estimate holds
uniformly in the shape of the graph (Theorem~\ref{prop:min-degree-transfer}).
A graph of large chromatic number contains such a bipartite subgraph.
This explains why the classical constant is unavoidable even though the
original graph need not be bipartite.

Denote by $K_{a,b}$ the complete bipartite graph whose two vertex classes
have cardinalities $a$ and $b$, respectively. The odd girth of a graph is
the length of its shortest odd cycle, and is defined to be $\infty$ if
the graph has no odd cycle. The following result constructs the graphs
needed for showing the limit in Theorem~\ref{th:envelope}.

\begin{theorem}\label{th:main}
For every integer $m\geq2$, every $\epsilon>0$ and every integer $g\geq3$,
there is a finite vertex-transitive simple graph $G$ of odd girth greater
than $g$ such that
\begin{align*}
 \vartheta(\overline{G})=\chi(G)=m,\qquad
 \kappa\left(K_{\left\lfloor \frac{m}{2}\right\rfloor,
 \left\lceil \frac{m}{2}\right\rceil}\right)
 \leq\kappa(G)\leq K_{\mathrm{G}}^{\mathbb{R}}+\epsilon
\end{align*}
where $\chi(G)$ denotes chromatic number of $G$.
\end{theorem}

The construction uses words with prescribed letter counts. Two words
are compatible when the pairs of letters across their coordinates have
one of several prescribed joint distributions. These distributions all
have the same sign correlations. Reading one randomly chosen coordinate
therefore rounds vectors to signs on every edge. To force theta to be
large, we are free to combine the very same distributions with
\emph{signed} coefficients. The resulting matrix gives a positive
semidefinite certificate for theta. The main step is to control its
spectrum after passing from independent letters to words of fixed
composition. We prove the required estimate directly in the appendix
and explain its relation to the multislice invariance principle
of Braverman, Khot, Lifshitz and Minzer \cite{BKLM}.

\begin{ac}
J. Wu was supported by grants from Beijing Institute of Mathematical Sciences and Applications.
J.~Wu was supported by NSFC (Grant no. 12371124).  
Fulin Yang is supported by NSFC (Grant no. 12601240)
\end{ac}

\section{Grothendieck constant for large average degree}\label{sec:universal-lower}

All graphs $G=(V, E)$ are finite, simple and undirected. Each edge is counted once.
For real weights $w=(w_{uv})_{uv\in E(G)}$, define
\begin{align*}
 \mathscr{I}_{G}(w)&=\max_{s_{v}\in\{-1,1\}}\sum_{uv\in E(G)} w_{uv}s_{u}s_{v}, &
 \mathscr{V}_{G,d}(w)&=\max_{x_{v}\in S^{d-1}}\sum_{uv\in E(G)}w_{uv}\langle x_{u},x_{v}\rangle .
\end{align*}
Set $\displaystyle \mathscr{V}_{G}(w)=\sup_{d\geq1} \mathscr{V}_{G,d}(w)$. The supremum is attained in dimension
at most $|V(G)|$ by the Gram matrix representation. The graph constant is
\begin{align}\label{eq:graph-grothendieck-constant}
 \kappa(G)=\sup_{w\ne0}\frac{\mathscr{V}_{G}(w)}{\mathscr{I}_{G}(w)}.
\end{align}
Independent fair signs give the
sign score mean zero and variance $\displaystyle \sum w_{uv}^{2}$, so $\mathscr{I}_{G}(w)>0$ for
nonzero weights. 
We omit $G$ from the notation when it is fixed.
Extending weights by zero shows that $\kappa$ is monotone under taking subgraphs. 
We write $[k]=\{1,\dots,k\}$ and use real Hilbert spaces except in the analytic continuation argument.
We use $\mathbf{1}_{E}$ for the indicator of an event $E$ and $\mathbf{1}$
for the constant-one function on the probability space under consideration.

For a real $k\times l$ matrix
$A=(A_{ab})_{a\in[k],\,b\in[l]}$, let $\mathscr{S}(A)$ be the maximum of
$\displaystyle \sum_{a=1}^{k}\sum_{b=1}^{l}A_{ab}s_{a}t_{b}$ over two
independently chosen sign vectors. Define
\begin{align*}
 \mathscr{V}(A)
 =\sup_{d\geq1}
 \max_{\substack{u_{a},v_{b}\in S^{d-1}\\
                  a\in[k],\,b\in[l]}}
 \sum_{a=1}^{k}\sum_{b=1}^{l}A_{ab}\langle u_{a},v_{b}\rangle.
\end{align*}
Taking the supremum over all finite matrix sizes gives
\begin{align}\label{eq:real-grothendieck-constant}
 K_{\mathrm{G}}^{\mathbb{R}}
 =\sup_{k,l\geq1}\ \sup_{0\ne A\in\mathbb{R}^{k\times l}}
 \frac{\mathscr{V}(A)}{\mathscr{S}(A)}.
\end{align}
Alon and Berger transferred matrix instances to graph supports using edge discrepancy \cite[Theorem~1.3]{AB}. 
The next estimate uses random labels on the two sides of a bipartite graph. 
Its error depends only on the size of the matrix, its largest entry and the average degree of the graph.

\begin{theorem}\label{prop:min-degree-transfer}
Let $H$ be a bipartite graph of average degree $D>0$. 
For every nonzero real $k\times l$ matrix $A$, let
$M=\max_{a\in[k],\,b\in[l]}|A_{ab}|$. Then
\begin{align*}
 \kappa(H)\geq
 \frac{\mathscr{V}(A)}
 {\mathscr{S}(A)+2klM\sqrt{\frac{k+l-2}{D}}} .
\end{align*}
Consequently $\kappa(H_{n})\to K_{\mathrm{G}}^{\mathbb{R}}$ for every sequence $(H_{n})_{n}$ of bipartite graphs whose average degrees tend to infinity.
\end{theorem}

Discard isolated vertices, which can only increase the average degree.
Write $L,R$ for the two vertex classes and $e=|E(H)|$ for the number of edges of $H$.
Set $p_{ij}=\frac{1}{e}$ on the edges and $p_{ij}=0$ elsewhere, and write $\displaystyle \mu_{i}=\sum_{j} p_{ij}$ and $\displaystyle \nu_{j}=\sum_{i} p_{ij}$. 
For a function $f$ on $R$ let $(Pf)(i)$ be its average over the neighbors of $i$.
The adjoint $P^{*}:L^{2}(L,\mu)\to L^{2}(R,\nu)$ averages over the neighbors on the other side.

\begin{lemma}\label{lem:label}
Choose independent uniform labels $\alpha_{i}\in[k]$ for $i\in L$. For
$a\in[k]$ and $C\geq0$ define the one-sided error
\begin{align*}
 D_{a}(C)=\sup_{\|f\|_{\infty}\leq C}
 \sum_{i\in L}\mu_{i}\big(k\mathbf{1}_{\{\alpha_{i}=a\}}-1\big)|(Pf)(i)|.
\end{align*}
Then $\mathbb{E} D_{a}(C)\leq C\sqrt{\frac{2(k-1)|R|}{e}}$.
\end{lemma}
\begin{proof}
Let $\alpha'$ be an independent copy of the labels and define
$\Delta_{i}=k(\mathbf{1}_{\{\alpha_{i}=a\}}-\mathbf{1}_{\{\alpha'_{i}=a\}})$.
Taking the expectation in $\alpha'$ outside the supremum gives an upper bound. 
Each $\Delta_{i}$ has a symmetric distribution, independently
across $i$.
We may therefore insert independent fair signs $\xi_{i}$.
Conditional on $\Delta$, the one-sided Rademacher contraction inequality for $x\mapsto |x|$ \cite[Theorem~7]{MZ} gives that
\begin{align*}
 \mathbb{E} D_{a}(C)\leq
 \mathbb{E}\sup_{\|f\|_{\infty}\leq C}\sum_{i}\mu_{i}\xi_{i}\Delta_{i}(Pf)(i)
 = C\,\mathbb{E}\sum_{j}\nu_{j}\big|(P^{*}(\xi\Delta))(j)\big|.
\end{align*}
For the contraction, absorb the sign of each $\Delta_{i}$ into $\xi_{i}$
and apply the absolute-value map to the coordinate
$\mu_{i}|\Delta_{i}|(Pf)(i)$. For the general symmetrization and contraction
principles see \cite[Chapter~4]{LT}.
Since $\mathbb{E}\Delta_{i}^{2}=2(k-1)$, the second moment of
$(P^{*}(\xi\Delta))(j)$ equals $\frac{2(k-1)}{\deg_{H}(j)}$. The estimate follows
from
\begin{align*}
 \sum_{j\in R}\frac{\nu_{j}}{\sqrt{\deg_{H}(j)}}
 =\frac{1}{e}\sum_{j\in R}\sqrt{\deg_{H}(j)}
 \leq \sqrt{\frac{|R|}{e}}.
\end{align*}
\end{proof}

\begin{proof}[Proof of Theorem~\ref{prop:min-degree-transfer}]
Independently label the right vertices by uniform $\beta_{j}\in[l]$.
Give edge $ij$ the weight $w_{ij}=kl\,p_{ij}A_{\alpha_{i}\beta_{j}}$.
Take vectors attaining $\mathscr{V}(A)$ and assign
$u_{\alpha_{i}},v_{\beta_{j}}$ at the endpoints. The two labels of each edge
are independent, so the expected vector score of this assignment is
$\mathscr{V}(A)$. In particular $\mathbb{E}\mathscr{V}_{H}(w)\geq \mathscr{V}(A)$.

Assigning the optimal signs of $A$ in the same way gives
$\mathbb{E}\mathscr{I}_{H}(w)\geq\mathscr{S}(A)$. We next bound the excess.

For a right-sign vector $t=(t_{j})_{j\in R}\in\{-1,1\}^{R}$ and
$a\in[k]$, define $f_{a,t}:R\to\mathbb{R}$ by
\begin{align*}
 f_{a,t}(j)=A_{a\beta_{j}}t_{j}.
\end{align*}
After maximizing over the left signs, the sign score corresponding to a
fixed $t$ satisfies that
\begin{align*}
 l\sum_{a,i}\mu_{i}k\mathbf{1}_{\{\alpha_{i}=a\}}
 |(Pf_{a,t})(i)|
 &\leq l\sum_{a,i}\mu_{i}|(Pf_{a,t})(i)|
 +l\sum_{a}D_{a}(M).
\end{align*}
In the first term, express each absolute value as a maximum over signs
$s=(s_{i,a})_{i\in L,\,a\in[k]}\in\{-1,1\}^{L\times[k]}$. For
$b\in[l]$, define
$h_{b,s}:L\to\mathbb{R}$ by
\begin{align*}
 h_{b,s}(i)=\sum_{a=1}^{k}A_{ab}s_{i,a}.
\end{align*}
The adjoint relation gives that, for every fixed $t$,
\begin{align*}
 l\sum_{a,i}\mu_{i}|(Pf_{a,t})(i)|
 &=l\max_{s}\sum_{a,i}\mu_{i}s_{i,a}(Pf_{a,t})(i)\\
 &=l\max_{s}\sum_{j}\nu_{j}t_{j}
 (P^{*}h_{\beta_{j},s})(j).
\end{align*}
Maximizing over the right-sign vector $t$ and interchanging the two
finite maxima gives that
\begin{align*}
 \max_{t}l\sum_{a,i}\mu_{i}|(Pf_{a,t})(i)|
 &=l\max_{s}\sum_{j}\nu_{j}|(P^{*}h_{\beta_{j},s})(j)|\\
 &=l\max_{s}\sum_{b,j}\nu_{j}\mathbf{1}_{\{\beta_{j}=b\}}
 |(P^{*}h_{b,s})(j)|.
\end{align*}

For $b\in[l]$ and $C\geq0$, define the right-side error by
\begin{align*}
 D'_{b}(C)=\sup_{\|h\|_{\infty}\leq C}
 \sum_{j\in R}\nu_{j}
 \bigl(l\mathbf{1}_{\{\beta_{j}=b\}}-1\bigr)|(P^{*}h)(j)|.
\end{align*}
Lemma~\ref{lem:label}, with the two vertex classes interchanged, gives that
\begin{align*}
 \mathbb{E}D'_{b}(C)\leq
 C\sqrt{\frac{2(l-1)|L|}{e}}.
\end{align*}
Since $\|h_{b,s}\|_{\infty}\leq kM$, it follows that
\begin{align*}
 \mathscr{I}_{H}(w)
 &\leq\max_{s}\sum_{b,j}\nu_{j}|(P^{*}h_{b,s})(j)|
 +l\sum_{a}D_{a}(M)+\sum_{b}D'_{b}(kM)\\
 &=\max_{s,\varepsilon}\sum_{i,j}p_{ij}
 \sum_{a=1}^{k}\sum_{b=1}^{l}
 A_{ab}s_{i,a}\varepsilon_{j,b}
 +l\sum_{a}D_{a}(M)+\sum_{b}D'_{b}(kM),
\end{align*}
where $\varepsilon=(\varepsilon_{j,b})_{j\in R,\,b\in[l]}$ ranges over
$\{-1,1\}^{R\times[l]}$.
For each fixed $ij$ the inner sum is at most $\mathscr{S}(A)$, and the $p_{ij}$
form a probability distribution. 
Taking expectations gives that
\begin{align*}
 \mathbb{E} \mathscr{I}_{H}(w)\leq \mathscr{S}(A)+klM
 \left(\sqrt{\frac{2(k-1)|R|}{e}}+\sqrt{\frac{2(l-1)|L|}{e}}\right).
\end{align*}
By the Cauchy--Schwarz inequality, the parenthesis is at most
$2\sqrt{\frac{k+l-2}{D}}$ since $\frac{2e}{|L|+|R|}\geq D$ after removal of isolates.
Combining this estimate with the vector-score estimate gives that
\begin{align*}
 \mathscr{V}(A)
 &\leq \mathbb{E}\mathscr{V}_{H}(w)\\
 &\leq \kappa(H)\mathbb{E}\mathscr{I}_{H}(w)\\
 &\leq \kappa(H)\left(
 \mathscr{S}(A)+2klM\sqrt{\frac{k+l-2}{D}}
 \right).
\end{align*}
This proves the stated estimate. The limiting assertion follows by fixing $A$, taking $D\to\infty$, and then taking the
supremum over $A$. The reverse bound $\kappa(H)\leq K_{\mathrm{G}}^{\mathbb{R}}$ follows from
bipartiteness.
\end{proof}

\begin{corollary}\label{cor:lower}
Every sequence of graphs with $\vartheta(\overline{G_{n}})\to\infty$ satisfies $\displaystyle \liminf_{n}\kappa(G_{n})\geq K_{\mathrm{G}}^{\mathbb{R}}$.
\end{corollary}
\begin{proof}
For each $n$, write $h_{n}=\chi(G_{n})$. A vertex-minimal
$h_{n}$-chromatic subgraph of $G_{n}$ has minimum degree at least
$h_{n}-1$, since otherwise an $(h_{n}-1)$-coloring extends across a
vertex of smaller degree. In a maximum cut of this subgraph,
each vertex has at least half its neighbors on the other side. The
crossing edges form a bipartite subgraph $H_{n}\subseteq G_{n}$ of
minimum degree at least $\frac{h_{n}-1}{2}$. Since
$h_{n}\geq\vartheta(\overline{G_{n}})$ \cite{Lovasz}, the average degrees
of $H_{n}$ tend to infinity. Monotonicity under subgraphs and
Theorem~\ref{prop:min-degree-transfer} now give the assertion.
\end{proof}

\section{Prescribing edge correlations}\label{sec:tables}

Suppose temporarily that each input vector is one of $p$ vectors $u_{1},\ldots,u_{p}$.
A letter $s\in A=\{-1,1\}^{p}$ prescribes a sign
for every possible input. The entry $s_{i}$ is the sign returned at $u_{i}$. Our first
task is to specify a joint law of two letters so that the signs they
return have the desired correlations. We will need a second table with
the same correlations and a different spectral property.

Let $Q=(Q(s,t))$ be a symmetric table, and let $\pi$ denote its strictly
positive row marginal, normalized by $\displaystyle\sum_{s}\pi(s)=1$.
Let $H=L^{2}(A,\pi)$ and define
\begin{align*}
 (P_{Q} f)(s)=\frac{1}{\pi(s)}\sum_{t\in A}Q(s,t)f(t).
\end{align*}
The operator is self-adjoint and fixes constants, also when $Q$ has
signed entries. Write $H_{0}=\mathbf{1}^{\perp}$ and let $J$ be orthogonal
projection onto the constants.

\begin{lemma}\label{lem:two}
Let $u_{1},\ldots,u_{p}\in\mathbb{Q}^{d}$ be unit vectors and let $c$ be
rational with $0<c<\frac{1}{K_{\mathrm{G}}^{\mathbb{R}}}$. Set $M_{ij}=c\langle u_{i},u_{j}\rangle$.
There exist a strictly positive rational probability table $Q_{0}$, a
rational signed table $R$, and a strictly positive rational probability
vector $\pi$ such that $Q_{0}$ and $R$ are symmetric, have common marginal
$\pi$, and satisfy
\begin{align*}
 \sum_{s,t}Q_{0}(s,t)s_{i}t_{j}=\sum_{s,t}R(s,t)s_{i}t_{j}=M_{ij}
 \qquad (i,j\in[p]).
\end{align*}
On $H_{0}=\mathbf{1}^{\perp}\subset L^{2}(A,\pi)$, both $P_{Q_{0}}$ and
$P_{R}$ have operator norm strictly less than one. In addition, $P_{R}$
is positive semidefinite.
\end{lemma}
\begin{proof}
The convex hull of the matrices $st^{\mathsf{T}}$, $s,t\in A$, has
support function $B\mapsto \mathscr{S}(B)$. 
By Grothendieck's inequality and separation it contains
$\left(\frac{\langle u_{i},u_{j}\rangle}{K_{\mathrm{G}}^{\mathbb{R}}}\right)_{ij}$.
Take a representing law for that matrix and mix it with the independent uniform law on $A^{2}$, giving weight $cK_{\mathrm{G}}^{\mathbb{R}}<1$ to the first law. 
Every pair of letters now has positive mass and the moment matrix is $M$.
Average under interchange of the letters and under simultaneous negation.
Both operations preserve $M$. 
These symmetries, the total mass and the prescribed moments are rational affine constraints.
Gaussian elimination shows that rational points are dense in their real solution space. 
A sufficiently close rational point therefore gives the required positive table $Q_{0}$. 
Its marginal $\pi$ is invariant under negation. 
Strict positivity and the Perron--Frobenius theorem give $\|P_{Q_{0}}|_{H_{0}}\|<1$.

It remains to preserve the moments while arranging positivity of the
operator. Define $F:\mathbb{R}^{p}\to H_{0}$ by $(Fa)(s)=a^{\mathsf{T}}s$. Its range
is centered by the symmetry of $\pi$. Set $C=F^{*}F$. Every sign word has
positive mass, so $C$ is invertible. Moreover $F^{*}P_{Q_{0}}F=M$ and
$FC^{-\frac{1}{2}}$ is an isometry. The compression
$C^{-\frac{1}{2}}MC^{-\frac{1}{2}}$ is positive semidefinite because $M$ is a Gram
matrix times $c$. Its norm is at most $\|P_{Q_{0}}|_{H_{0}}\|$. Now set
\begin{align*}
 P_{R}=J+FC^{-1}MC^{-1}F^{*}.
\end{align*}
On $\operatorname{ran} F$ this operator is unitarily equivalent to the
compression above. It fixes constants, vanishes on the remaining
orthogonal subspace, and satisfies $F^{*}P_{R}F=M$. Its entries in the
letter basis are rational since $F^{*}$ in that basis uses the rational
weights $\pi(s)$. Thus $R(s,t)=\pi(s)(P_{R})_{s,t}$ is a rational
symmetric table with marginal $\pi$ and the required moments.
\end{proof}

\section{Realizing the signed table on finite words}\label{sec:transfer}
Let $A$ be an arbitrary finite alphabet. Assume that $Q_{0}$ and $R$ are
symmetric rational tables, and let $\pi$ denote their common strictly
positive marginal. Assume that $Q_{0}$ is entrywise strictly positive and
that the spectral conclusions of Lemma~\ref{lem:two} hold. All tables on the affine line
$Q(z)=(1-z)Q_{0}+zR$ share the marginal and every linear moment on which
the two endpoints agree. Near zero the real tables are strictly positive.
Farther along the line lies the positive semidefinite operator $P_{R}$.

\begin{lemma}\label{lem:analytic}
Given $\gamma>0$ and any sufficiently small interval $(0,\tau)$, there
are rational $z_{1},\ldots,z_{b}$ in that interval and real
$a_{1},\ldots,a_{b}$ summing to one such that, letting
$Q_{j}=Q(z_{j})$,
\begin{align*}
 \sup_{k\geq1}\left\|
 \sum_{j=1}^{b} a_{j} P_{Q_{j}}^{\otimes k}-P_{R}^{\otimes k}\right\|<\gamma .
\end{align*}
\end{lemma}
\begin{proof}
Complexify $H_{0}$ and let $B(z)=P_{Q(z)}|_{H_{0}}$. The open convex set
$D=\{z\in\mathbb{C}:\|B(z)\|<1\}$ contains $[0,1]$. The map
\begin{align*}
 \Phi(z)=\big(1,B(z),B(z)^{\otimes2},B(z)^{\otimes3},\ldots\big)
\end{align*}
is holomorphic on $D$ with values in the $c_{0}$ direct sum of the
operator spaces on $H_{0}^{\otimes k}$. This space consists of sequences
whose operator norms tend to zero, with the supremum norm. On every
compact subset of $D$, geometric decay makes the finite tensor
truncations converge uniformly.

Any continuous linear functional vanishing on $\Phi(z)$ for all rational
$z\in(0,\tau)$ vanishes at $\Phi(1)$ by the scalar identity theorem.
The Hahn--Banach theorem puts $\Phi(1)$ in the closed linear span of these values.
Approximate it within $\frac{\gamma}{3}$. Taking real parts of the coefficients
preserves that bound because the operators have real matrices at real
arguments. The zeroth coordinate bounds the discrepancy between the
coefficient sum and one. Add the discrepancy to a single coefficient.
Each sampled $\Phi(z_{j})$ has norm one, so the corrected error is at most
$\frac{2\gamma}{3}$. This proves the uniform estimate for the centered tensor
powers. In $H^{\otimes k}$, decompose each factor into constants and
$H_{0}$. On each resulting summand the operators reduce to centered tensor
powers of order at most $k$, with exact equality on constants.
\end{proof}

For integral $N\pi$, let $X_{N}$ be the set of words of length $N$
with exactly $N\pi(s)$ occurrences of letter $s$, equipped with the
uniform measure. For a strictly positive table $Q$ with $NQ$ integral, let
$T_{Q,N}$ send an input $x$ to a uniformly chosen word $y$ having
empirical joint table $Q$ with $x$. Concretely, the ordered pair $(s,t)$
must occur exactly $NQ(s,t)$ times among the coordinates $(x_{i},y_{i})$.
Such outputs exist by partitioning the positions of each input letter
into the prescribed counts. The table is symmetric and every input word
has the same number of possible outputs. Thus $T_{Q,N}$ is a symmetric
stochastic matrix.

For self-adjoint operators $S$ and $T$, we write $S\preceq T$ when
$T-S$ is positive semidefinite. In the proposition below, $I$ denotes
the identity operator on $L^{2}(X_{N})$.

\begin{proposition}\label{prop:kernel}
For each $\delta>0$, one can select strictly positive rational tables
$Q_{j}=Q(z_{j})$ arbitrarily close to $Q_{0}$ and coefficients $a_{j}\in\mathbb{R}$
summing to one so that, for every sufficiently large integer $N$ for
which all $NQ_{j}$ have integer entries, the following relations hold:
\begin{align*}
 T_{N}=\sum_{j} a_{j} T_{Q_{j},N}\quad\text{on }L^{2}(X_{N})
 \qquad\text{with}\qquad
 T_{N}\mathbf{1}=\mathbf{1},\qquad -\delta I\preceq T_{N}\preceq I.
\end{align*}
\end{proposition}
\begin{proof}
Set $r=\|P_{R}|_{H_{0}}\|<1$ and choose $2\gamma<\min\{\delta,1-r\}$.
Use Lemma~\ref{lem:analytic} to fix the tables and the coefficients.
For every $k$, $P_{R}^{\otimes k}$ is positive semidefinite and has norm
at most $r$ on the orthogonal complement of the constants. Every
summand there has at least one centered factor. It follows that on
centered functions all the spectra of $\sum_{j} a_{j}P_{Q_{j}}^{\otimes k}$ lie
in the fixed interval $[-\gamma,r+\gamma]$.

The spectral transfer lemma, Lemma~\ref{lem:exact-type-spectral-transfer}
of the appendix, now places the centered spectrum of $T_{N}$ in
$[-2\gamma,r+2\gamma]$ for all sufficiently large admissible $N$.
On constants $T_{N}$ acts as the identity. The coefficients can be large
and of either sign. They are chosen before $N$, so the transfer only
has to treat a fixed finite linear combination.
\end{proof}

\begin{remark}
One can also obtain this transfer from the multislice invariance principle \cite[Theorem~3.10, arXiv version]{BKLM}. 
For a fixed table the joint word is uniform on a single orbit. 
Strict positivity ensures connectivity. 
Indeed, input words differing by one transposition of unequal
letters share an output neighbor, obtained by placing the same output letter in the two positions and filling the remaining counts. 
The fixed-count couplings in \cite[Remark~2.15 and Proposition~4.6]{BKLM}
apply on both the letter alphabet and the pair alphabet. The marginal
coupling can be chosen once for all the tables because they share $\pi$.
The theorem then compares each exact-table bilinear form with the
product form through the same contraction on functions. In the appendix
we prove directly the centered spectral statement needed here.
\end{remark}

\section{Graphs with prescribed theta}\label{sec:construction}

We will choose a dimension before choosing the graph. This order is possible because a proper coloring controls the error in reducing the vector dimension, uniformly in the number of vertices. 
Gaussian projection and normalization also appear in the rank-constrained Grothendieck inequalities of Bri\"et, de Oliveira Filho and Vallentin \cite{BOV}.

\begin{lemma}\label{lem:rank}
If $G$ is $m$-colorable and $d\geq2$, then for every real weighting $w$,
\begin{align*}
 \mathscr{V}_{G,d}(w)\geq \left(1-\frac{m}{d}\right)\mathscr{V}_{G}(w).
\end{align*}
\end{lemma}
\begin{proof}
Choose unit vectors attaining $\mathscr{V}(-w)$ and tensor each with the regular
simplex vector belonging to its color. Distinct colors have inner
product $-\frac{1}{m-1}$, so $\mathscr{V}(-w)\leq(m-1)\mathscr{V}(w)$ for $m\geq2$. The
edgeless case is immediate.

Write
\begin{align*}
 \mathscr{Q}_{w}(x)=\sum_{uv\in E}w_{uv}\langle x_{u},x_{v}\rangle.
\end{align*}
Let $x$ attain $\mathscr{V}(w)$, and let $g_{v}$ be the image of $x_{v}$
under a common $d$-row matrix whose entries are independently distributed
according to $\mathcal{N}(0,\frac{1}{d})$. Let $\Omega$ denote the underlying probability space.
Write $h_{v}=\frac{g_{v}}{\|g_{v}\|}$ and $a=\mathbb{E}\|g_{v}\|$, which is
independent of $v$. Values on the null event $g_{v}=0$ may be chosen
arbitrarily. Let $r_{v}=h_{v}-ag_{v}$. Gaussian regression gives that
\begin{align*}
 \mathbb{E}\langle r_{v},g_{u}\rangle
 =\langle x_{v},x_{u}\rangle\,
   \mathbb{E}\bigl(\|g_{v}\|-a\|g_{v}\|^{2}\bigr)=0 .
\end{align*}
In particular $\mathbb{E}\|r_{v}\|^{2}=1-a^{2}$. Regard the $r_{v}$ as vectors in
$L^{2}(\Omega;\mathbb{R}^{d})$. Their common norm and the definition of $\mathscr{V}(-w)$
give that
\begin{align*}
 \mathbb{E}\mathscr{Q}_{w}(r)\geq-(1-a^{2})\mathscr{V}(-w).
\end{align*}
Consequently
\begin{align*}
\mathscr{V}_{d}(w)\geq\mathbb{E} \mathscr{Q}_{w}(h)
 \geq a^{2} \mathscr{V}(w)-(1-a^{2})\mathscr{V}(-w)
 \geq\bigl(1-m(1-a^{2})\bigr)\mathscr{V}(w).
\end{align*}
It remains to bound $1-a^{2}$. If $X$ is the norm of a standard Gaussian
in $\mathbb{R}^{d}$, then $a=\frac{\mathbb{E} X}{\sqrt{d}}$. Integration by parts against the
density proportional to $x^{d-1}e^{-\frac{x^{2}}{2}}$ gives that
$\mathbb{E} X=(d-1)\mathbb{E}\left(\frac{1}{X}\right)$ for $d\geq2$. Since
$\mathbb{E} X\,\mathbb{E}\left(\frac{1}{X}\right)\geq1$, we have $a^{2}\geq\frac{d-1}{d}$.
\end{proof}

\begin{proof}[Proof of Theorem~\ref{th:main}]
Fix $m,\epsilon,g$. Choose a rational $c<\frac{1}{K_{\mathrm{G}}^{\mathbb{R}}}$ sufficiently close to
$\frac{1}{K_{\mathrm{G}}^{\mathbb{R}}}$, and then choose $\eta>0$ small and $d>m$ large enough that
\begin{align}
 \left[c(1-\eta)^{2}\left(1-\frac{m}{d}\right)\right]^{-1}
 \leq K_{\mathrm{G}}^{\mathbb{R}}+\epsilon .
 \label{eq:choices}
\end{align}
Let
\begin{align*}
 B_{2}^{d}=\{x\in\mathbb{R}^{d}:\|x\|_{2}\leq1\}
\end{align*}
denote the closed Euclidean unit ball. Choose finitely many rational unit
vectors $u_{1},\ldots,u_{p}$ whose convex hull contains
$(1-\eta)B_{2}^{d}$. Rational points are dense on the unit sphere by
stereographic projection. A sufficiently fine finite net has the required
containment, as is seen by testing its support function in each unit
direction.

\smallskip
\noindent\emph{Compatible words.}
Use Lemma~\ref{lem:two} for this net, letting $s_{i}$ denote the sign read
at setting $i$ from a letter $s$. To prescribe odd girth, attach one extra
bit to each letter. On this bit take a strictly positive symmetric
rational joint law $D$ with fair marginals and agreement probability
less than $\frac{1}{2g}$. Let $U$ be the joint law of two independent fair
bits. Replace $Q_{0}$ by $Q_{0}\otimes D$ and $R$ by $R\otimes U$.
The sign readings ignore the bit and retain the prescribed moments.
The first new transition is strictly positive and stochastic. The
second is a tensor product of $P_{R}$ with the projection onto constants
in the bit coordinate, so it is positive semidefinite and strictly
contracting on the centered subspace.

Choose $\displaystyle\delta<\frac{1}{m-1}$ and apply
Proposition~\ref{prop:kernel}.
Require the selected tables to lie so close to the enlarged $Q_{0}$ that every one of
them has bit agreement probability below $\frac{1}{g}$. Choose a sufficiently
large common multiple $N$ of the denominators of the selected tables such
that Proposition~\ref{prop:kernel} applies, and let $X_{N}$ be the resulting
set of words. Denote the signed kernel provided by
Proposition~\ref{prop:kernel} by $T_{N}$. Our vertices are the pairs
$(i,x)\in[m]\times X_{N}$.
Two vertices are adjacent if their colors differ and the empirical joint
table of their words belongs to the selected set. Symmetry of each table
makes this a simple undirected graph. Permuting colors and simultaneously
permuting word positions acts transitively on its vertices. On an odd
cycle each bit position must agree across some edge, since the bit cannot
alternate all the way around the cycle. Every edge contributes fewer
than $\frac{N}{g}$ agreements. Hence an odd cycle has more than $g$ edges.

\smallskip
\noindent\emph{Certifying theta.}
Let $J_{m}$ and $I_{m}$ denote the all-ones and identity $m\times m$
matrices, respectively, and let $I_{X}$ denote the identity on
$L^{2}(X_{N})$. Using the signed kernel $T_{N}$ supplied by
Proposition~\ref{prop:kernel}, define
\begin{align*}
 Z=I_{m}\otimes I_{X}+(J_{m}-I_{m})\otimes T_{N} .
\end{align*}
This matrix has diagonal one, row sum $m$ and zero entries at distinct
nonadjacent vertices. On the constant color direction it acts as
$I_{X}+(m-1)T_{N}$ and on the orthogonal color directions as
$I_{X}-T_{N}$. Both
operators are positive semidefinite. In the trace-one characterization
of theta, one maximizes the sum of all entries of a positive semidefinite
matrix of trace one whose entries vanish on the edges of the input graph
\cite{Lovasz,Knuth}. Thus $\frac{Z}{|V(G)|}$ is feasible for
$\vartheta(\overline{G})$ with value $m$. The first-coordinate coloring
gives the reverse inequalities $\vartheta(\overline{G})\leq\chi(G)\leq m$.

\smallskip
\noindent\emph{Rounding the vectors.}
First assign to each vertex a net vector. Choose one uniformly random
position $j\in[N]$ for the whole graph. At a vertex with word $x$ and
assigned vector $u_{a}$, read the $a$th sign of the letter $x_{j}$. Along
an edge $xy$ with settings $a,b$, the expected product satisfies that
\begin{align*}
 \frac{1}{N}\sum_{j=1}^{N} (x_{j})_{a} (y_{j})_{b}
   =M_{ab}=c\langle u_{a},u_{b}\rangle ,
\end{align*}
because every allowed table has these moments. Now give each vertex $z=(i,x)$ an arbitrary unit vector $v_{z}\in\mathbb{R}^{d}$.
At $z$, draw a net vector with mean $(1-\eta)v_{z}$, using independent
draws at distinct vertices and choosing the shared position independently.
The expected product on each edge $zz'$ is then exactly
$c(1-\eta)^{2}\langle v_{z},v_{z'}\rangle$.
Summation against any real weights gives that
\begin{align*}
 \mathscr{I}_{G}(w)\geq c(1-\eta)^{2} \mathscr{V}_{G,d}(w).
\end{align*}
Lemma~\ref{lem:rank} and \eqref{eq:choices} now imply the required upper
bound for $\kappa(G)$.

Finally choose any compatible word pair $x,y$. Such a pair exists since the
letter counts in each selected table are integral. Take the vertex with
word $x$ from each of $\left\lfloor \frac{m}{2}\right\rfloor$ colors and the vertex with word
$y$ from each of the remaining colors. Every cross edge is present.
Monotonicity of $\kappa$ gives the asserted lower bound.
\end{proof}

\begin{proof}[Proof of Theorem~\ref{th:envelope}]
Corollary~\ref{cor:lower} gives the lower limit. For the reverse inequality,
let $m=\lceil t\rceil$ and $\epsilon=\frac{1}{m}$, and choose the
corresponding graphs from Theorem~\ref{th:main}. Their theta values are at least $t$ and their graph
constants are at most $K_{\mathrm{G}}^{\mathbb{R}}+\frac{1}{m}$. In particular their constants converge
to $K_{\mathrm{G}}^{\mathbb{R}}$, even if the required odd girth also tends to infinity.
\end{proof}

\appendix
\section{A spectral comparison for exact joint tables}
\label{sec:exact-type-transfer}

Let $\mathcal{A}$ be an alphabet of size $q$ and let
$Q_{1},\ldots,Q_{h}$ be strictly positive symmetric rational probability
tables on $\mathcal{A}^{2}$. Let $\pi$ denote their common marginal. The corresponding
self-adjoint Markov operators on $L^{2}(\pi)$ have entries
$P_{j}(a,b)=\frac{Q_{j}(a,b)}{\pi(a)}$. An integer $N$ is admissible if all
$NQ_{j}(a,b)$ are integers. Let $X_{N}$ consist of the words with
exactly $N\pi(a)$ occurrences of each letter $a$, equipped with the
uniform measure.
For $x\in X_{N}$, the kernel $T_{j,N}$ chooses $y$ uniformly among
the words with
\begin{align*}
 \#\{i:(x_{i},y_{i})=(a,b)\}=NQ_{j}(a,b)\qquad(a,b\in\mathcal{A}).
\end{align*}
Each such $y$ belongs to $X_{N}$. All rows have the same number of
possible outputs and the relation is symmetric, so $T_{j,N}$ is
self-adjoint. Permuting the positions commutes with every $T_{j,N}$.

\begin{lemma}\label{lem:exact-type-spectral-transfer}
Let $a_{1},\ldots,a_{h}\in\mathbb{R}$ satisfy
$\displaystyle\sum_{j}a_{j}=1$, and fix
$\rho_{-}\leq0\leq\rho_{+}$.
For every $k\geq1$, assume that the spectrum of $\displaystyle B_{k}=\sum_{j} a_{j}P_{j}^{\otimes k}$
on the orthogonal complement of the constants in $L^{2}(\pi^{\otimes k})$
is contained in $[\rho_{-},\rho_{+}]$.
Along admissible $N\to\infty$, the spectrum
of $\displaystyle T_{N}=\sum_{j} a_{j}T_{j,N}$ on $\mathbf{1}^{\perp}\subset L^{2}(X_{N})$ is
contained in $[\rho_{-}-o(1),\rho_{+}+o(1)]$.
\end{lemma}

\begin{proof}
The one-letter case is immediate. 
Assume $q\geq2$ and write $\displaystyle T_{N}=\sum_{j} a_{j}T_{j,N}$. 

\smallskip\noindent\emph{Functions of a fixed set of positions.}
Fix a set of $k$ positions, independent of $N$. 
Functions of those positions form an invariant subspace.
Indeed, conditional on the input word, the output letters on positions carrying $a$ are assigned by sampling without replacement from a row containing $NQ_{j}(a,b)$ copies of each $b$. 
The rows are sampled independently. 
For an ordered input tuple $u\in\mathcal{A}^{k}$ and output tuple $v\in\mathcal{A}^{k}$ let $d_{ab}$ count the occurrences
of $(a,b)$ and $\displaystyle d_{a}=\sum_{b} d_{ab}$. 
The induced matrix entry admits
\begin{align*}
 \prod_{a\in\mathcal{A}}
  \frac{\prod_{b\in\mathcal{A}}(NQ_{j}(a,b))_{d_{ab}}}
       {(N\pi(a))_{d_{a}}}
 \ \longrightarrow\ \prod_{i=1}^{k} P_{j}(u_{i},v_{i}),
\end{align*}
where 
\begin{align*}
    (z)_{l}=z(z-1)\cdots(z-l+1),\quad(z)_{0}=1 .
\end{align*}
For large $N$ every input tuple is possible. Its probability under the
uniform measure on $X_{N}$ is
\begin{align*}
 \nu_{N,k}(u)=\frac{\prod_{s} (N\pi(s))_{d_{s}}}{(N)_{k}}
 \longrightarrow \pi^{\otimes k}(u).
\end{align*}
Thus the projection $J_{N,k}$ taking the mean with respect to $\nu_{N,k}$
converges entrywise to the projection $J_{k}$ taking the product mean.
On this fixed set of positions the matrix of $T_{N}-J_{N,k}$ converges to
$B_{k}-J_{k}$. To make the passage to the spectrum explicit despite the
varying measures, identify functions on these positions with
$\mathbb{R}^{\mathcal{A}^{k}}$ and set
\begin{align*}
 D_{N,k}&=\operatorname{diag}(\nu_{N,k}),
 &D_{k}&=\operatorname{diag}(\pi^{\otimes k}).
\end{align*}
For all sufficiently large $N$, these diagonal matrices are positive
definite, and for the corresponding self-adjoint realizations, one has
\begin{align*}
 D_{N,k}^{\frac{1}{2}}(T_{N}-J_{N,k})D_{N,k}^{-\frac{1}{2}}
 \longrightarrow
 D_{k}^{\frac{1}{2}}(B_{k}-J_{k})D_{k}^{-\frac{1}{2}}
\end{align*}
in operator norm. Indeed, this follows from the entrywise convergence
above and the fact that the dimension $|\mathcal{A}|^{k}$ is fixed. The
limit has spectrum in $[\rho_{-},\rho_{+}]$, since it is similar to
$B_{k}-J_{k}$, which vanishes on constants and agrees with $B_{k}$ on
the orthogonal complement of the constants. Hence the continuity of the eigenvalues of
self-adjoint matrices implies that the centered spectrum on these
positions lies in
$[\rho_{-}-o_{k}(1),\rho_{+}+o_{k}(1)]$ as $N\to\infty$ at fixed $k$.
Let $\mathcal{U}_{k}$ be the span of the
functions depending on any $k$ positions. The centered spaces obtained
by permuting the positions span $\mathcal{U}_{k}\cap\mathbf{1}^{\perp}$. Each is
invariant under the self-adjoint $T_{N}$ and has an eigenbasis. Consequently
the same spectral inclusion holds on their span.

\smallskip\noindent\emph{Erasing a random set of positions.}
We first establish a factorization for a single table $Q=Q_{j}$.
Fix $b\in\mathcal{A}$ and set $L=\min_{a} NQ(a,b)$. Given a uniform input
$X$, sample a uniform $L$-set $S$ of positions, independently of $X$.
Set $Y_{i}=b$ on $S$. On $S^{\mathrm{c}}$ use the remaining joint counts
\begin{align*}
 NQ(a,d)-\mathbf{1}_{\{d=b\}}\#\{i\in S:X_{i}=a\}
 \qquad(a,d\in\mathcal{A})
\end{align*}
and choose the assignments within each input letter uniformly.
All these counts are nonnegative because $|S|=L$. Conditional on $X$,
the output law is invariant under every permutation preserving $X$.
These permutations act transitively on its possible outputs of the
prescribed joint type, so the output law is exactly $T_{j,N}(X,\cdot)$.
Moreover the histogram on $S$ is determined by $X$ on $S^{\mathrm{c}}$.
Thus $X$ and $Y$ are conditionally independent given
$(S,X|_{S^{\mathrm{c}}})$. For functions $f,g$ on the slice,
the Cauchy--Schwarz inequality and stationarity give that
\begin{align*}
 |\langle f,T_{j,N}g\rangle|
 \leq \left(\mathbb{E}_{S,X}
       |\mathbb{E}[f(X)\mid S,X|_{S^{\mathrm{c}}}]|^{2}\right)^{\frac{1}{2}}
       \|g\|_{2} .
\end{align*}

For fixed $S$, the conditional expectation inside this bound is the
orthogonal projection onto functions invariant under permutations
within $S$. Let $\mathfrak{S}_{N}$ denote the symmetric group on the $N$
positions. For a fixed $L$-set $S$, let $\mathfrak{S}_{L}$ denote the
subgroup of $\mathfrak{S}_{N}$ that permutes the positions in $S$ and
fixes its complement pointwise. If $\lambda\vdash N$, meaning that
$\lambda$ is a partition of $N$, let $V_{\lambda}$ denote the irreducible
$\mathfrak{S}_{N}$-representation indexed by $\lambda$, and let
$V_{\lambda}^{\mathfrak{S}_{L}}$ denote its subspace of
$\mathfrak{S}_{L}$-invariant vectors. When $L\leq\lambda_{1}$, let $(L)$
denote the one-row partition of $L$ and let $\lambda/(L)$ denote the
skew Young diagram obtained by removing the Young diagram $(L)$ from
the upper-left corner of $\lambda$.

The missing letters are uniform over all orders of their known
histogram. Averaging the projections over $S$ gives a central operator
for $\mathfrak{S}_{N}$. On any irreducible constituent of shape
$\lambda\vdash N$, this operator acts by
\begin{align*}
 \tau_{\lambda}=
 \frac{\dim(V_{\lambda}^{\mathfrak{S}_{L}})}{\dim V_{\lambda}}
 =\frac{f^{\lambda/(L)}}{f^{\lambda}},
\end{align*}
where $f^{\nu}$ denotes the number of standard Young tableaux of the
straight or skew shape $\nu$, and the numerator is zero for
$L>\lambda_{1}$. The first
identity follows by taking the trace of the central average and the
second by the branching rule. Only shapes with at most $q$ rows occur because
the slice is the permutation module induced from the stabilizer of a
word, a Young subgroup with $q$ factors. These facts and the hook-length
formula used below are recalled in \cite{Sagan}.

\smallskip\noindent\emph{Bounding the remaining spectrum.}
Set $l=N-\lambda_{1}$ and $\mu=(\lambda_{2},\lambda_{3},\ldots)$. If
$L\leq\lambda_{1}$, choosing the $l$ labels below the first row of a skew
tableau shows that $f^{\lambda/(L)}\leq\binom{N-L}{l} f^{\mu}$.
Let $\lambda'$ denote the conjugate partition of $\lambda$, so that
$\lambda'_{d}$ is the number of boxes in the $d$th column. The
hook-length formula, applied to the hooks in the first row, gives that
\begin{align*}
 f^{\lambda}=\frac{\binom{N}{l}f^{\mu}}{H_{\lambda}},\qquad
 H_{\lambda}=\prod_{d=1}^{\lambda_{2}}
 \left(1+\frac{\lambda'_{d}-1}{\lambda_{1}-d+1}\right).
\end{align*}
For $l\leq \frac{N}{3}$, $\log H_{\lambda}\leq \frac{l}{N-2l+1}\leq1$, since the
numerators sum to $l$. For every $l$ the bound $\lambda'_{d}\leq q$
gives $H_{\lambda}\leq\binom{\lambda_{1}+q-1}{q-1}$. Finally,
$\frac{\binom{N-L}{l}}{\binom{N}{l}}\leq\left(1-\frac{L}{N}\right)^{l}$.
Since
\begin{align*}
 \frac{L}{N}=\min_{a\in\mathcal{A}}Q_{j}(a,b)>0
\end{align*}
is fixed, these estimates give constants $C_{j},\gamma_{j}>0$ such that
\begin{align*}
 \tau_{\lambda}\leq C_{j} e^{-\gamma_{j} l}
\end{align*}
uniformly in $N$ and $\lambda$. For $l>\frac{N}{3}$ the fixed-degree polynomial
in $N$ from the binomial bound is absorbed by the exponential in $l$.

The space $\mathcal{U}_{k}$ contains the full isotypic components with
$\lambda_{1}\geq N-k$. Indeed, the subspace of functions of the first
$k$ positions is the invariant subspace under permutations of the last
$N-k$ positions. The branching rule gives nonzero invariants in
$V_{\lambda}$ exactly when the row $(N-k)$ fits in $\lambda$.
Their translates span each such irreducible copy, including every
copy when a shape occurs with multiplicity. Therefore on
$\mathcal{U}_{k}^{\perp}$ every constituent has $l>k$. For any $f$ there,
the averaged conditional second moment above is at most
$C_{j} e^{-\gamma_{j} k}\|f\|_{2}^{2}$. Taking the supremum over unit $g$
in the factorization estimate and using self-adjointness gives that
\begin{align*}
 \|T_{N}|_{\mathcal{U}_{k}^{\perp}}\|
 \leq\sum_{j} |a_{j}|\sqrt{C_{j}}\,e^{-\frac{\gamma_{j}k}{2}}.
\end{align*}
Given a tolerance, first choose $k$ to make this expression smaller
than the tolerance. Then take $N$ large enough for the centered
fixed-$k$ estimate. Since $0\in[\rho_{-},\rho_{+}]$, the two reducing spaces
$\mathcal{U}_{k}\cap\mathbf{1}^{\perp}$ and $\mathcal{U}_{k}^{\perp}$ together give the
claimed inclusion.
\end{proof}

\section*{Declaration of generative AI use}

During the preparation of this work, the authors used generative AI
tools to improve the language and readability of the manuscript and
to assist with developing and checking mathematical arguments.
The authors reviewed and revised the AI-assisted content and verified
the mathematical statements and proofs.
The authors take full responsibility for the accuracy and integrity
of the manuscript.

\end{document}